\documentclass[11pt]{article}

\usepackage[a4paper,margin=2.7cm]{geometry}
\usepackage[T1]{fontenc}
\usepackage[utf8]{inputenc}
\usepackage{lmodern}
\usepackage{microtype}
\usepackage{amsmath,amssymb,amsthm,mathtools}
\usepackage{enumitem}
\usepackage[hidelinks]{hyperref}
\usepackage{authblk}
\usepackage{tikz}

\newtheorem{theorem}{Theorem}[section]
\newtheorem{lemma}[theorem]{Lemma}
\newtheorem{proposition}[theorem]{Proposition}
\newtheorem{corollary}[theorem]{Corollary}
\newtheorem{conjecture}[theorem]{Conjecture}
\newtheorem{claim}{Claim}
\renewcommand{\theclaim}{\arabic{claim}}

\theoremstyle{remark}

\newenvironment{subproof}
  {\begin{proof}[Proof of Claim~\theclaim]}
  {\end{proof}}

\newcommand{\fall}[2]{(#1)_{#2}}
\newcommand{\E}{\mathbb E}
\newcommand{\Prb}{\mathbb P}
\newcommand{\abs}[1]{\lvert#1\rvert}
\newcommand{\cG}{\mathcal G}
\newcommand{\join}{\mathbin{\vee}}

\title{A Proof of Tomescu's Generalized Coloring Conjecture}
\author[1]{Shuang Sun\thanks{Email: \texttt{chocolatesun@sjtu.edu.cn}.}}
\author[1]{Yan Wang\thanks{Email: \texttt{yan.w@sjtu.edu.cn}.}}
\author[2]{Jiasheng Zeng\thanks{Email: \texttt{jzengbl@connect.ust.hk}.}}

\affil[1]{School of Mathematical Sciences, Shanghai Jiao Tong University,
Shanghai 200240, China}

\affil[2]{Department of Mathematics, Hong Kong University of Science and Technology,
Clear Water Bay, Hong Kong, China}
\date{}

\begin{document}

\maketitle

\begin{abstract}
In 1971, Tomescu conjectured that every connected graph $G$ on $n$
vertices with chromatic number $k\ge4$ has at most
$k!(k-1)^{n-k}$ proper $k$-colorings, with equality attained only by
graphs obtained from $K_k$ by attaching trees to its vertices.
In 1990, he proposed the more general conjecture that every connected
$k$-chromatic graph on $n$ vertices has at most
$\fall qk(q-1)^{n-k}$ proper $q$-colorings for every integer $q\ge k$,
with the same extremal graphs.  Fox, He, and Manners proved the
original conjecture for every $k\ge4$, while Knox and Mohar proved
the generalized conjecture for $k=4$ and $k=5$.  In this paper, we
completely prove Tomescu's generalized conjecture for all
$q\ge k\ge4$, and show that equality occurs if and only if $G$ is
obtained from $K_k$ by attaching trees to its vertices.
\end{abstract}

\section{Introduction}\label{sec:introduction}
All graphs are finite and simple.
For a graph $G$, its order and size are $|V(G)|$ and $|E(G)|$, and
we write $e(G)=|E(G)|$. We denote by $\alpha(G)$ the maximum size of
an independent set in $G$. For $X\subseteq V(G)$, let $G[X]$ denote
the subgraph of $G$ induced by $X$. For $v\in V(G)$, let $N_G(v)$
denote the neighborhood of $v$ and let $d_G(v)=|N_G(v)|$.
We write $N(v)$ and $d(v)$ for $N_G(v)$ and $d_G(v)$ when no
confusion can arise.
For a vertex $v$ and a nonempty set $X\subseteq V(G)$, let
$\operatorname{dist}_G(v,X)$ denote the minimum graph distance from
$v$ to a vertex of $X$. A nonedge is a pair of distinct nonadjacent
vertices. We write $\Prb$ and $\E$ for probability and expectation.
Let $q$ be a positive integer and let $G=(V,E)$ be a graph.  A proper
$q$-coloring of $G$ is a map $f:V\to[q]$ such that $f(u)\ne f(v)$
whenever $uv\in E$.  The chromatic number $\chi(G)$ is the least
integer $q$ for which a proper $q$-coloring exists.  We write $P_G(q)$
for the number of proper $q$-colorings of $G$. For a fixed graph $G$, this function is a polynomial in $q$, called the chromatic polynomial of $G$.
We use
$
(q)_k=q(q-1)\cdots(q-k+1),
(q)_0=1.
$

The study of chromatic polynomials began with Birkhoff~\cite{Birkhoff}, who
introduced them in an analytic approach to the Four Color Problem.
Birkhoff~\cite{Birkhoff1930} subsequently obtained further estimates for
planar graphs, and Birkhoff and Lewis~\cite{BirkhoffLewis} developed the
subject in depth. Whitney~\cite{Whitney} extended the theory to general
graphs and established its basic algebraic framework; see also the classical
survey of Read~\cite{Read} and the monograph of Dong, Koh, and
Teo~\cite{DongKohTeo}. Despite this long history, many natural extremal
questions for chromatic polynomials remain difficult.

Maximizing the number of proper colorings also arose in the algorithmic work
of Wilf~\cite{Wilf}, Bender and Wilf~\cite{BenderWilf}, and
Linial~\cite{Linial}, who asked for the maximum of $P_G(q)$ among graphs with
prescribed order and size. Early results in this direction were obtained by
Lazebnik~\cite{Lazebnik1989,Lazebnik1990,Lazebnik1991},
Dohmen~\cite{Dohmen1993,Dohmen1998}, Lazebnik, Pikhurko, and
Woldar~\cite{LazebnikPikhurkoWoldar}, and Simonelli~\cite{Simonelli}. Loh,
Pikhurko, and Sudakov~\cite{LohPikhurkoSudakov} and Ma and
Naves~\cite{MaNaves} substantially advanced this problem; the latter work
also showed that the proposed extremal graph can depend delicately on the
parameters. Recently, Fuentes~\cite{Fuentes} proved a sharp result in a
Tur\'an-type case; see also the survey of Lazebnik~\cite{LazebnikSurvey}.
More generally, since a proper $q$-coloring is a graph homomorphism from $G$
to $K_q$, these questions belong to the broader study of extremal graph
homomorphism counts; see Lov\'asz~\cite{Lovasz}, Engbers~\cite{Engbers2015},
and Engbers and Galvin~\cite{EngbersGalvin}.

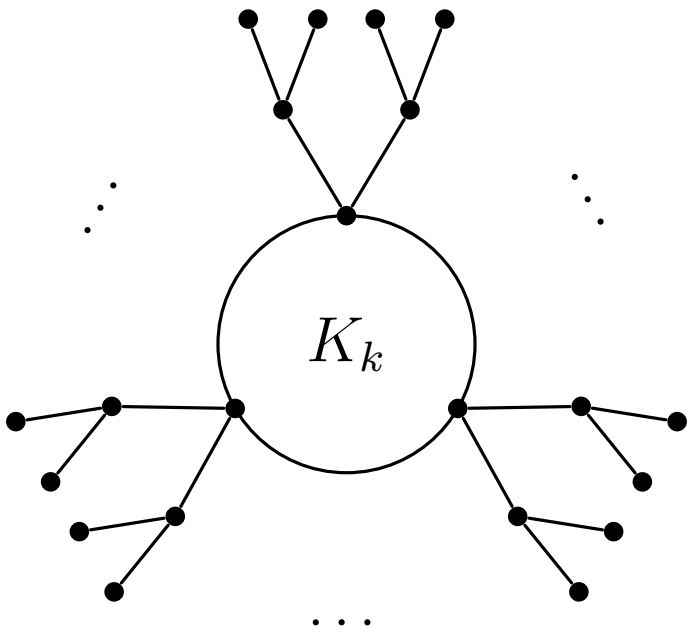
\begin{figure}[htbp]
\centering
\begin{tikzpicture}[
    line width=0.6pt,
    line cap=round,
    dot/.style={circle, fill=black, inner sep=1.3pt}
]
\draw (0,0) circle[radius=0.85];
\node at (0,0) {\large $K_k$};

\foreach \ang in {90,210,330} {
    \begin{scope}[rotate=\ang]
        \node[dot] (u) at (0.85,0) {};
        \foreach \y in {-0.42,0.42} {
            \node[dot] (r) at (1.55,\y) {};
            \node[dot] (a) at (2.15,{\y-0.23}) {};
            \node[dot] (b) at (2.15,{\y+0.23}) {};
            \draw (u)--(r)--(a) (r)--(b);
        }
    \end{scope}
}

\node[rotate=-60] at (30:1.85) {$\cdots$};
\node[rotate=60] at (150:1.85) {$\cdots$};
\node at (270:1.85) {$\cdots$};

\end{tikzpicture}
\caption{A graph obtained from $K_k$ by attaching trees to its vertices.}
\label{fig:extremal-graph}
\end{figure}

We consider a different extremal problem, in which the order and chromatic
number are prescribed. Suppose that $G$ is a connected graph with
$\chi(G)=k$ containing a copy of $K_k$. There are $\fall qk$ ways to color
this clique with $q$ colors. Once the clique is colored, we may order the
remaining vertices so that each vertex has a previously colored neighbor; at
each step, at least one color is forbidden, leaving at most $q-1$ choices.
Consequently,
$$
P_G(q)\le \fall qk(q-1)^{|V(G)|-k}.
$$
Equality is attained when $G$ is obtained from $K_k$ by attaching trees to
its vertices; here and throughout, this means that every component $T$ of
$G-V(K_k)$ is a tree with exactly one edge between $T$ and $K_k$ (see
Figure~\ref{fig:extremal-graph}). Motivated by this construction,
Tomescu~\cite{Tomescu1971} proposed Conjecture~\ref{conj:tomescu-original}
in 1971.

\begin{conjecture}[Tomescu, 1971]\label{conj:tomescu-original}
 Let $G$ be a connected graph on $n$ vertices with
 $\chi(G)=k\ge4$.  Then
 $$
 P_G(k)\le k!(k-1)^{n-k}.
 $$
 Equality holds if and only if $G$ is obtained from $K_k$ by attaching
 trees to its vertices.
\end{conjecture}

The restriction $k\ge4$ is essential. For $k=2$, every connected bipartite
graph has exactly two proper $2$-colorings, so the upper bound holds whereas
the equality characterization fails. For $k=3$, odd cycles of length at least
five, together with graphs obtained by attaching trees to them, have more
proper $3$-colorings than the proposed bound. In 1972,
Tomescu~\cite{Tomescu1972} determined the maximum number of proper
$3$-colorings of connected $3$-chromatic graphs.
Tomescu~\cite{Tomescu1994,Tomescu1997} later obtained further extremal
results for $2$-connected graphs and $3$-chromatic blocks.

The extremal construction above extends beyond the diagonal choice $q=k$,
suggesting that the same family might maximize the entire chromatic
polynomial rather than only its value at the chromatic number. Evidence for
this came from planar graphs. In 1990, Tomescu~\cite{Tomescu1990} proved that
every connected planar $4$-chromatic graph satisfies the corresponding bound
for every integer $q\ge4$, with the same extremal family, and also determined
the maximal chromatic polynomials of connected planar $3$-chromatic graphs.
These results led him to formulate Conjecture~\ref{conj:tomescu-general},
extending Conjecture~\ref{conj:tomescu-original}; see also Fox, He, and
Manners~\cite[Conjecture~12]{FoxHeManners}.

\begin{conjecture}[Tomescu, 1990]\label{conj:tomescu-general}
 Let $G$ be a connected graph on $n$ vertices with
 $\chi(G)=k\ge4$.  Then, for every integer $q\ge k$,
 $$
 P_G(q)\le \fall qk(q-1)^{n-k}.
 $$
 Equality holds if and only if $G$ is obtained from $K_k$ by attaching
 trees to its vertices.
\end{conjecture}

Beyond planar graphs, several special cases of
Conjecture~\ref{conj:tomescu-general} have since been settled. Brown and
Erey~\cite{BrownErey} established improved general upper bounds and verified
the inequality when $q$ is sufficiently large in terms of the order and
chromatic number. Erey~\cite{EreyIndependence} proved the conjecture under
the assumption $\alpha(G)\le2$, and he later reduced the
$4$-chromatic case to a finite family of $3$-connected nonplanar graphs~\cite{Erey2018}.
Engbers and Erey~\cite{EngbersErey} verified further cases, including
$4$-chromatic claw-free graphs and $k$-chromatic line graphs. More recently,
Long and Ren~\cite{LongRen} gave sufficient conditions involving the clique
number and maximum degree, while Long and Cai~\cite{LongCai} proved the
conjecture when $G$ has an independent cutset $T$ of size at most two such
that $G-T$ has $\alpha(G)$ components.

Decisive progress came from two directions. On the diagonal case $q=k$, Fox,
He, and Manners~\cite{FoxHeManners} proved
Conjecture~\ref{conj:tomescu-original} for every $k\ge4$ using an entropy
argument that exposes a uniformly random proper coloring in a random vertex
order, and Engbers, Erey, Fox, and He~\cite{EngbersEreyFoxHe} subsequently
obtained sharp refinements under additional connectivity assumptions. For
general $q\ge k$, Knox and Mohar~\cite{KnoxMohar4,KnoxMohar5} proved
Conjecture~\ref{conj:tomescu-general} for $k=4$ and $k=5$, including the
equality characterization. In the $4$-chromatic case, Knox and
Mohar~\cite{KnoxMohar4} developed tools for extending precolorings and
studying list chromatic polynomials, establishing a more general result that
implies a conjecture of Brown, Erey, and Li~\cite{BrownEreyLi}. Nevertheless,
Conjecture~\ref{conj:tomescu-general} remained open for all $q>k\ge6$.

The main result of this paper resolves Conjecture~\ref{conj:tomescu-general}
in full.

\begin{theorem}\label{thm:main}
 Let $G$ be a connected graph on $n$ vertices with
 $\chi(G)=k\ge4$.  Then, for every integer $q\ge k$,
 $$
 P_G(q)\le \fall qk(q-1)^{n-k}.
 $$
 Equality holds if and only if $G$ is obtained from $K_k$ by attaching
 trees to its vertices.
\end{theorem}

We briefly outline the proof for the remaining range $q>k\ge6$.
First, passing to a minimal $k$-chromatic induced subgraph
reduces the problem to noncomplete $k$-critical graphs, and we consider a
counterexample $G$ of minimum order $n$. The structure theorem of
Gallai~\cite{Gallai} decomposes every $k$-critical graph of order at most
$2k-2$ into a join of two smaller critical graphs, ruling out such
counterexamples by induction on $q$; hence we may assume that $n\ge2k-1$.
For any nonedge $uv$ of $G$, identifying $u$ and $v$ yields a connected
$k$-chromatic graph $G/uv$ of order $n-1$, whose proper $q$-colorings are in
bijection with those of $G$ assigning the same color to $u$ and $v$.
Applying the induction hypothesis to $G/uv$ gives the collision bound
$$
\Prb(c(u)=c(v))\le\frac1{q-1},
$$
where $c$ is chosen uniformly at random from all proper $q$-colorings of $G$.

Next, we apply the Overprediction Lemma of Fox, He, and
Manners~\cite{FoxHeManners} by exposing $c$ in a uniformly random vertex
order. At each vertex $v$, the resulting upper bound depends on the number of
distinct colors appearing on its earlier neighbors. The collision bound above
controls repetitions among nonadjacent neighbors. The key point is that
adjacent neighbors of $v$ never receive the same color, so every edge inside
$N(v)$ produces an additional loss in the local entropy estimate.

For $q\ge9$, convexity bounds the main term at each vertex by its value at
degree $k-1$, and summing the edge losses gives a triangle correction term.
Applying an inequality of Fox, Tidor, and
Zhang~\cite{FoxTidorZhang} relating the numbers of triangles and edges to the
chromatic number reduces all orders $n\ge2k-1$ to the endpoint $n=2k-1$,
which is settled by an explicit analytic estimate. 
The only remaining pairs $(q,k)$ with $q<9$ are $(7,6)$, $(8,6)$, and
$(8,7)$. For these cases, we combine a discrete entropy estimate, convexity,
and the edge lower bound of Dirac~\cite{Dirac} to reduce the problem to
$n=2k-1$.

Finally, the reduction to a $k$-critical induced subgraph yields the upper
bound in Theorem~\ref{thm:main} for every connected $k$-chromatic graph.
Combining the strict bound for noncomplete $k$-critical subgraphs with a
spanning forest argument then establishes the equality characterization.

The remainder of the paper is organized as follows. In
Section~\ref{sec:reductions}, we reduce the problem to critical graphs,
derive the nonedge identification estimate, and rule out small orders via
Gallai's theorem. Section~\ref{sec:entropy} develops the local and global
entropy estimates. In Section~\ref{sec:critical}, we establish the strict
bound for noncomplete critical graphs in both the general range $q\ge9$ and
the exceptional cases $(q,k)=(7,6),(8,6),(8,7)$. Finally, we complete the
proof of Theorem~\ref{thm:main} and establish the equality characterization
in Section~\ref{sec:main}.

\section{Critical graphs and minimal counterexamples}\label{sec:reductions}
In this section, we establish the reductions and structural properties
needed for the entropy argument. First, we show that it suffices to prove
the desired bound for $k$-critical graphs. Next, combining vertex
identification with the minimality of a counterexample yields a uniform
upper bound on the probability that two nonadjacent vertices receive the
same color. Finally, we apply Gallai's decomposition theorem to rule out all
noncomplete $k$-critical counterexamples of order at most $2k-2$.
Consequently, it suffices to consider a noncomplete $k$-critical graph of
order at least $2k-1$ in which every nonedge satisfies this probability
bound.

A graph is \emph{$k$-critical} if it has chromatic number $k$ and every
proper induced subgraph is $(k-1)$-colorable, following the convention of
Fox, Tidor, and Zhang~\cite{FoxTidorZhang} in their formulation of Gallai's
theorem. To reduce to critical graphs, we take a minimal $k$-chromatic
induced subgraph and compare its proper $q$-colorings with those of the
whole graph. Once a coloring of this subgraph is fixed, connectedness allows
us to order the remaining vertices so that each has a previously colored
neighbor, and hence contributes a factor of at most $q-1$.

\begin{lemma}\label{lem:critical-core}
 Let $G$ be connected with $\chi(G)=k$, and let $H$ be a minimal
 $k$-chromatic induced subgraph of $G$.  If $h=\abs{V(H)}$, then
 $P_G(q)\le P_H(q)(q-1)^{n-h}$.
\end{lemma}

\begin{proof}
 Let $U=V(G)\setminus V(H)$.
 Since $G$ is connected and $V(H)\neq\emptyset$, for every vertex
 $v\in U$ there exists a shortest path in $G$ from $v$ to $V(H)$.
 Such a path is induced and meets $V(H)$ only at its terminal vertex.
 Order the vertices of $U$ as $v_1,v_2,\ldots,v_{n-h}$ in
 nondecreasing order of their distance from $V(H)$.  For each $i$,
 choose a shortest path $P_i$ from $v_i$ to $V(H)$, and let $p_i$ be
 the neighbor of $v_i$ on $P_i$.  Then
 $d_G(p_i,V(H))=d_G(v_i,V(H))-1$.  Hence $p_i$ belongs either to
 $V(H)$ or to $\{v_1,\ldots,v_{i-1}\}$.

 Fix a proper $q$-coloring $\varphi$ of $H$.
 We now color the vertices of $U$ successively in the order
 $v_1,v_2,\ldots,v_{n-h}$.  Suppose that
 $v_1,\ldots,v_{i-1}$ have already been colored and that the resulting
 partial coloring is proper.  Let
 $N_i^-=N_G(v_i)\cap\bigl(V(H)\cup\{v_1,\ldots,v_{i-1}\}\bigr)$.
 Every vertex of $N_i^-$ has already been colored.  Moreover,
 $p_i\in N_i^-$, so $N_i^-\neq\emptyset$.

 In order to preserve properness, the color assigned to $v_i$ must
 differ from every color appearing on $N_i^-$.  Since $N_i^-$ is
 nonempty, at least one of the $q$ colors is forbidden.  Therefore
 $v_i$ has at most $q-1$ possible colors.  %If the vertices of $N_i^-$ use several distinct colors, then the number of choices is even smaller.  
 Thus
 $P_G(q)\le P_H(q)(q-1)^{n-h}$.
\end{proof}

Next, we convert the minimality of a counterexample into a local
probability bound. Since the diagonal case $q=k$ and the cases $k\in\{4,5\}$
are already settled, we induct first on $q$ and then, for fixed $q$, on the
number of vertices. For any nonedge $uv$, identifying $u$ and $v$ yields a
smaller connected $k$-chromatic graph. This gives the following bound on the
probability that $u$ and $v$ receive the same color.

\begin{lemma}\label{lem:contraction}
 Let $G$ be a noncomplete $k$-critical graph on $n$ vertices, and assume that Theorem~\ref{thm:main} holds for all graphs with fewer than $n$ vertices at the same $q$. If $P_G(q)\ge\fall qk(q-1)^{n-k}$, then, for every nonedge
 $uv$ and a uniformly random proper $q$-coloring $c$ of $G$, we have
 $\Prb(c(u)=c(v))\le1/(q-1)$.
\end{lemma}

\begin{proof}
 For a nonedge $uv$, let $G/uv$ denote the simple graph obtained from
 $G$ by identifying $u$ and $v$ into a single vertex $w$.  The new
 vertex $w$ is adjacent to every vertex that was adjacent to at least
 one of $u$ and $v$, and all other adjacencies are unchanged.

 We first show that $\chi(G/uv)=k$.  Suppose that
 $\chi(G/uv)\le k-1$.  Then any proper $(k-1)$-coloring of $G/uv$
 gives a proper $(k-1)$-coloring of $G$ by assigning both $u$ and
 $v$ the color of $w$.
 On the other hand, since $G$ is $k$-critical, the proper subgraph
 $G-\{u,v\}$ is $(k-1)$-colorable.  Since
 $G/uv-w=G-\{u,v\}$, we may color $G-\{u,v\}$ with $k-1$ colors and
 assign a new color to $w$.  This gives a proper $k$-coloring of
 $G/uv$, and hence $\chi(G/uv)\le k$.  Therefore
 $\chi(G/uv)=k$.

 We next compare the proper $q$-colorings of $G/uv$ with those of
 $G$.  Every proper $q$-coloring of $G/uv$ gives a proper
 $q$-coloring of $G$ in which $u$ and $v$ receive the same color, by
 assigning both $u$ and $v$ the color of $w$.  Conversely, every
 proper $q$-coloring of $G$ with $c(u)=c(v)$ gives a proper
 $q$-coloring of $G/uv$ after identifying $u$ and $v$.  Thus there exists a bijection between these
 two sets of colorings.  Since $c$ is chosen
 uniformly from all proper $q$-colorings of $G$, it follows that
 $\Prb(c(u)=c(v))=P_{G/uv}(q)/P_G(q)$.

 The graph $G/uv$ is connected, has $n-1$ vertices, and has chromatic
 number $k$.  Therefore, the induction hypothesis gives
 $P_{G/uv}(q)\le\fall qk(q-1)^{n-k-1}$.
 By the assumption on $G$, we also have
 $P_G(q)\ge\fall qk(q-1)^{n-k}$.  Consequently,
 $$
 \Prb(c(u)=c(v))
 =
 \frac{P_{G/uv}(q)}{P_G(q)}
 \le
 \frac{\fall qk(q-1)^{n-k-1}}
      {\fall qk(q-1)^{n-k}}
 =
 \frac1{q-1}.
 $$
\end{proof}

For fixed $q$, we may therefore assume that $G$ is a noncomplete
$k$-critical graph of minimum order for which the desired strict
inequality fails. Lemma~\ref{lem:contraction} then applies to every
nonedge of $G$.
It remains to rule out $k$-critical counterexamples whose order is too
small for the later estimates. For disjoint graphs $A$ and $B$, their
\emph{join} $A\join B$ is obtained by adding all edges between $V(A)$ and
$V(B)$. 
For this, we use Gallai's decomposition theorem, which states that every
sufficiently small critical graph is the join of two smaller ones.

\begin{theorem}[Gallai \cite{Gallai}; see also
Fox--Tidor--Zhang \cite{FoxTidorZhang}]
\label{thm:gallai}
 Let $G$ be a $k$-critical graph with $\abs{V(G)}\le2k-2$.
 Then there exist positive integers $a$ and $b$ with $a+b=k$, an
 $a$-critical graph $A$, and a $b$-critical graph $B$ such that
 $G=A\join B$.
\end{theorem}

If $G=A\join B$, then every proper $q$-coloring of $G$ assigns disjoint sets
of colors to $A$ and $B$. This relates $P_G(q)$ to the chromatic polynomials
of $A$ and $B$ at values smaller than $q$. We treat the cases $\chi(A)\le3$
and $\chi(B)\le3$ directly, and apply the induction hypothesis for smaller
values of $q$ otherwise. Together with Theorem~\ref{thm:gallai}, this rules
out all noncomplete $k$-critical counterexamples of order at most $2k-2$.

\begin{lemma}\label{lem:join}
 Suppose Theorem~\ref{thm:main} holds for all smaller values of $q$.
 If $G$ is a noncomplete $k$-critical graph with
 $\abs{V(G)}\le2k-2$, then
 $P_G(q)<\fall qk(q-1)^{\abs{V(G)}-k}$.
\end{lemma}

\begin{proof}
 By Theorem~\ref{thm:gallai}, write $G=A\join B$, where
 $\chi(A)+\chi(B)=k$.  Let $s_i(A)$ be the number of partitions of
 $V(A)$ into $i$ nonempty independent sets.  Since the colors used on $A$ and $B$ must be disjoint, we have
$$
P_G(q)=
\sum_{i=\chi(A)}^{\min\{|V(A)|,q\}}
s_i(A)\fall qi P_B(q-i),
$$
since $\fall qi=0$ whenever $i>q$.

 We first prove a bound for critical graphs with fewer available colors.

 \begin{claim}\label{clm:small-critical}
 If $C$ is $c$-critical and $c\le y\le q-1$, then
 $P_C(y)\le\fall yc(q-1)^{\abs{V(C)}-c}$, with strict inequality
 whenever $C$ is not complete.
 \end{claim}

 \begin{subproof}
 The claim is immediate for $c=1,2$.  If $c=3$, then
 $C=C_{2\ell+1}$ for some $\ell\ge1$, and
 $$
 \begin{aligned}
 P_C(y)
 &=
 \fall y3\sum_{j=0}^{\ell-1}(y-1)^{2j}\\
 &\le
 \fall y3 y^{2\ell-2}\\
 &\le
 \fall y3(q-1)^{2\ell-2}.
 \end{aligned}
 $$
 The first inequality is strict when $\ell\ge2$, or equivalently when
 $C\neq K_3$.

 If $c\ge4$, then $y<q$.  By the induction hypothesis,
 $$
 P_C(y)
 \le
 \fall yc(y-1)^{\abs{V(C)}-c}
 \le
 \fall yc(q-1)^{\abs{V(C)}-c}.
 $$
 The first inequality is strict whenever $C$ is not complete.
 \end{subproof}

Throughout the above sum, $q-i$ is a nonnegative integer.
If $i>q-\chi(B)$, then
$0\le q-i<\chi(B)$, and thus
$P_B(q-i)=0$.  If $i\le q-\chi(B)$, then
$q-i\ge\chi(B)$, so Claim~\ref{clm:small-critical} gives
$$
P_B(q-i)\le
\fall{q-i}{\chi(B)}
(q-1)^{\abs{V(B)}-\chi(B)}.
$$
 Hence, we have
 $$
 \begin{aligned}
 P_G(q)
 &\le
 (q-1)^{\abs{V(B)}-\chi(B)}
 \sum_i s_i(A)\fall qi\fall{q-i}{\chi(B)}\\
 &=
 (q-1)^{\abs{V(B)}-\chi(B)}
 \fall q{\chi(B)}P_A(q-\chi(B)).
 \end{aligned}
 $$
 Here we used
 $\fall qi\fall{q-i}{\chi(B)}=\fall q{i+\chi(B)}$ and
 $\fall q{i+\chi(B)}
 =\fall q{\chi(B)}\fall{q-\chi(B)}i$.

 Since $\chi(A)+\chi(B)=k$ and $q\ge k$, we have
 $\chi(A)\le q-\chi(B)\le q-1$.  Applying
 Claim~\ref{clm:small-critical} to $A$, we obtain
 $$
 P_A(q-\chi(B))
 \le
 \fall{q-\chi(B)}{\chi(A)}
 (q-1)^{\abs{V(A)}-\chi(A)}.
 $$
 Therefore, we have
 $$
 \begin{aligned}
 P_G(q)
 &\le
 \fall q{\chi(B)}
 \fall{q-\chi(B)}{\chi(A)}
 (q-1)^{
 \abs{V(A)}+\abs{V(B)}-\chi(A)-\chi(B)}\\
 &=
 \fall qk(q-1)^{\abs{V(G)}-k}.
 \end{aligned}
 $$

 Since $G$ is not complete, at least one of $A$ and $B$ is not
 complete.  In this case the corresponding application of
 Claim~\ref{clm:small-critical} is strict.  Hence
 $P_G(q)<\fall qk(q-1)^{\abs{V(G)}-k}$.
\end{proof}

For fixed $q$, let $G$ be a noncomplete $k$-critical counterexample of
minimum order $n$. By the preceding reductions, $n\ge2k-1$ and
Lemma~\ref{lem:contraction} applies to every nonedge of $G$.
We will use
these two properties in the entropy estimates of the next section.

\section{Entropy estimates}\label{sec:entropy}

In this section, we derive an upper bound on $\log P_G(q)$. Applied in a
random vertex ordering, the Overprediction Lemma bounds $\log P_G(q)$ using
the colors available at each vertex. First, we establish a local estimate for
a subset of neighbors of a vertex. Next, we compare these estimates for
subsets of different sizes. Finally, we sum the local estimates to obtain a
bound involving the number of triangles in $G$.

We begin with the following entropy inequality of Fox, He, and
Manners~\cite{FoxHeManners}, which bounds $\log P_G(q)$ via the expected
logarithmic number of choices available along a fixed vertex ordering.

\begin{lemma}[Fox--He--Manners \cite{FoxHeManners}, Overprediction Lemma]\label{lem:overprediction}
Let $G$ be a graph with $\chi(G)\le q$, and let $\pi$ be an ordering of $V(G)$. For a proper $q$-coloring $c$ of $G$ and a vertex $v\in V(G)$, let $X_\pi(c,v)$ be the number of colors that do not appear on neighbors of $v$ preceding $v$ in the ordering $\pi$, and put $$ X_\pi(c)=\prod_{v\in V(G)}X_\pi(c,v). $$ If $c$ is chosen uniformly at random from all proper $q$-colorings of $G$, then $$ P_G(q)\le \exp\bigl(\E_c[\log X_\pi(c)]\bigr). $$ 
\end{lemma}

Now choose $\pi$ uniformly at random from all orderings of $V(G)$,
independently of $c$. For each vertex $v\in V(G)$, let $Y_v$ be the number
of colors appearing on the neighbors of $v$ before $v$ in $\pi$. Then
$X_\pi(c,v)=q-Y_v$. By averaging Lemma~\ref{lem:overprediction} over $\pi$, we have $
\log P_G(q)\le\sum_{v\in V(G)}\E\log(q-Y_v),
$
where the expectation is taken over both $c$ and $\pi$.

For an integer $d\ge0$ and $u\in[0,1]$, set $B_d=\binom d2/(q-1)$ and
$D_d(u)=q-du+B_du^2$. For $d\le q-1$, we have $D_d(u)\ge q-d>0$. For
$q-1<d\le2q-1$, we have $D_d(u)\ge q-d(q-1)/(2(d-1))\ge1$. Thus we may
define $H_q(d)=\int_0^1\log D_d(u)\,du$ for $0\le d\le2q-1$. The next lemma
bounds $\E\log(q-Y_v)$ using a subset $S\subseteq N(v)$. Its main term
depends only on $|S|$, and each edge of $G[S]$ contributes an extra
negative term.

\begin{lemma}\label{lem:local}
 Let $c$ be a uniformly random proper $q$-coloring of $G$, and let
 $\pi$ be a uniformly random ordering of $V(G)$, chosen independently
 of $c$.  Let $S\subseteq N(v)$ have size $d\le2q-1$, and put
 $h=e(G[S])$.  Let $Y_v(S)$ be the number of colors appearing on the
 vertices of $S$ that precede $v$ in $\pi$.  Suppose that
 $\Prb(c(x)=c(y))\le1/(q-1)$ for every nonedge $xy$ of $G$.  Then
 $$\E\log(q-Y_v(S))\le H_q(d)-h/(3q(q-1)).$$
\end{lemma}

\begin{proof}
 Condition on the restriction of $c$ to $S$.  Suppose that it uses
 $m$ colors, and let $\lambda_i$ be the number of vertices receiving
 the $i$th color.  Thus
 $\lambda=(\lambda_1,\ldots,\lambda_m)$ and
 $\sum_{i=1}^m\lambda_i=d$.  Set
 $b(\lambda)=\sum_i\binom{\lambda_i}{2}$.

 Give $v$ and the vertices of $S$ independent uniform labels in
 $[0,1]$, and order them by increasing label.  This gives a uniformly
 random relative ordering.  Conditional on the label of $v$ being
 $t$, let $Y_t$ be the number of colors appearing on vertices of $S$
 whose labels are smaller than $t$.

 For each color class, let $A_i$ be the event that one of its vertices
 has label smaller than $t$.  Let
 $x_1,\ldots,x_{\lambda_i}$ be the vertices in this color class, and
 let $E_j$ be the event that the label of $x_j$ is smaller than $t$.
 Then $A_i=\bigcup_{j=1}^{\lambda_i}E_j$.  Since the labels are
 independent, $\Prb(E_j)=t$ and
 $\Prb(E_j\cap E_\ell)=t^2$ for $j\neq\ell$. 
 Since $\Prb(A_i)\ge\lambda_i t-\binom{\lambda_i}{2}t^2$,
 $$
 \E(Y_t\mid\lambda)
 \ge
\sum_i\left(\lambda_i t-\binom{\lambda_i}{2}t^2\right)=
t\sum_i\lambda_i
-
t^2\sum_i\binom{\lambda_i}{2}=
dt-b(\lambda)t^2.
 $$

 The function $x\mapsto\log(q-x)$ is concave and decreasing.  Hence
 Jensen's inequality gives
 $$
 \begin{aligned}
 \E\bigl(\log(q-Y_t)\mid\lambda\bigr)
 &\le
 \log\bigl(q-\E(Y_t\mid\lambda)\bigr)\le
 \log\bigl(q-dt+b(\lambda)t^2\bigr).
 \end{aligned}
 $$

 For fixed $t$, the function
 $b\mapsto\log(q-dt+bt^2)$ is concave and increasing.  Moreover,
 $b(\lambda)$ counts the pairs of vertices in $S$ that receive the
 same color.  Adjacent vertices never receive the same color, while
 every nonadjacent pair receives the same color with probability at
 most $1/(q-1)$.  Thus
 $$
 \begin{aligned}
 \E b(\lambda)
 &\le
 \frac{\binom d2-h}{q-1}=B_d-\frac{h}{q-1}.
 \end{aligned}
 $$
 Hence, by
Jensen's inequality and the bound on $\E b(\lambda)$, we have

$$
\begin{aligned}
\E\log(q-Y_t)
&=
\E_\lambda\!\left[
\E\bigl(\log(q-Y_t)\mid\lambda\bigr)
\right]\le
\E_\lambda\log\bigl(q-dt+b(\lambda)t^2\bigr)\\
&\le
\log\bigl(q-dt+\E b(\lambda)t^2\bigr)\le
\log\left(
q-dt+
\left(B_d-\frac{h}{q-1}\right)t^2
\right).
\end{aligned}
$$
Since the label $t$ of $v$ is uniform on $[0,1]$, averaging over $t$
gives
$$
\E\log(q-Y_v(S))
\le
H_{q,d}\left(B_d-\frac{h}{q-1}\right),
$$
where
$H_{q,d}(B)=\int_0^1\log(q-dt+Bt^2)\,dt$.

The function $H_{q,d}(B)$ is increasing and concave.  Hence
$$
H_{q,d}\left(B_d-\frac{h}{q-1}\right)
\le
H_{q,d}(B_d)
-
\frac{h}{q-1}H_{q,d}'(B_d).
$$
Since
$$
H_{q,d}'(B_d)
=
\int_0^1
\frac{t^2}{q-dt+B_dt^2}\,dt
$$
and $H_{q,d}(B_d)=H_q(d)$, we obtain
$$
\E\log(q-Y_v(S))
\le
H_q(d)
-
\frac{h}{q-1}
\int_0^1
\frac{t^2}{q-dt+B_dt^2}\,dt.
$$
Since $B_d\ge0$, the function $q-dt+B_dt^2$ is convex in $t$.
Hence, for $t\in[0,1]$,
$
q-dt+B_dt^2
\le
\max\{q,q-d+B_d\}.
$
Moreover, $d\le2q-1$ implies
$B_d=d(d-1)/(2(q-1))\le d$.  Thus
$q-d+B_d\le q$, and hence
$q-dt+B_dt^2\le q$ for every $t\in[0,1]$.  Therefore
$$
\int_0^1
\frac{t^2}{q-dt+B_dt^2}\,dt
\ge
\frac1q\int_0^1t^2\,dt
=
\frac1{3q}.
$$
It follows that
$$
\E\log(q-Y_v(S))
\le
H_q(d)-\frac{h}{3q(q-1)}.
$$
\end{proof}

Since $G$ is $k$-critical, every vertex has degree at least $k-1$.
By Lemma~\ref{lem:local}, we will use sets of size between
$k-1$ and $2q-1$.  We therefore compare $H_q(d)$ on this interval. The next lemma shows that all these terms are at
most $H_q(k-1)$.

\begin{lemma}\label{lem:degree-comparison}
 If $q\ge9$, $5\le k<q$, and $k-1\le d\le2q-1$, then
 $H_q(d)\le H_q(k-1)$.
\end{lemma}

\begin{proof}
For fixed $t\in[0,1]$, the definitions of $D_{d-1}(t)$,
$D_d(t)$, and $D_{d+1}(t)$ give
$$
D_{d-1}(t)D_{d+1}(t)-D_d(t)^2
=
\frac{t^2}{q-1}
\left(
1+(d-1)t-\frac{d(d-1)}{2(q-1)}t^2
\right).
$$
The quadratic
$1+(d-1)t-d(d-1)t^2/(2(q-1))$ is concave in $t$ and is
nonnegative at both endpoints of $[0,1]$ when $d\le2q-1$.
Consequently, $d\mapsto\log D_d(t)$ is discretely convex for every
$t\in[0,1]$.  After integration, $d\mapsto H_q(d)$ is also
discretely convex.
 Moreover,
 $D_{d+1}(t)-D_d(t)=t(dt/(q-1)-1)\le0$ whenever $d\le q-1$.
 Thus $H_q(d)$ is nonincreasing for $d\le q$.

 A discretely convex sequence attains its maximum on a finite interval
 at an endpoint.  Therefore, for $k-1\le d\le2q-1$, we have
 $H_q(d)\le\max\{H_q(k-1),H_q(2q-1)\}$.  Since $k<q$, we have
 $k-1\le q-2$, and hence $H_q(k-1)\ge H_q(q-2)$.  It is therefore
 enough to prove $H_q(2q-1)<H_q(q-2)$.

 We compare these two values by separating a common logarithmic
 integral.  The following identities hold:
 $$
 \begin{aligned}
 \frac{D_{q-2}(t)}{q-1}
 &=
 \left(1-t+\frac{t^2}{2}\right)
 \left(
 1+
 \frac{1+t-\frac32t^2}
 {(q-1)\left(1-t+\frac12t^2\right)}
 +
 \frac{t^2}
 {(q-1)^2\left(1-t+\frac12t^2\right)}
 \right),\\
 \frac{D_{2q-1}(t)}{q-1}
 &=
 \left(1-2t+2t^2\right)
 \left(
 1+
 \frac{1-t+t^2}
 {(q-1)\left(1-2t+2t^2\right)}
 \right).
 \end{aligned}
 $$

 Let $f(t)=1-t+t^2/2$.  Then
 $1-2t+2t^2=f(2t)$ and $f(2-t)=f(t)$.  The substitution $x=2t$
 therefore gives
 $$
 \int_0^1\log\left(1-t+\frac{t^2}{2}\right)\,dt
 =
 \int_0^1\log(1-2t+2t^2)\,dt.
 $$
Since
$$
\begin{aligned}
\frac{1+t-\frac32t^2}{f(t)}
&=-3-2\frac{f'(t)}{f(t)}
  +\frac{4}{1+(t-1)^2},\\
\frac{t^2}{f(t)}
&=2+2\frac{f'(t)}{f(t)},\\
\frac{1-t+t^2}{f(2t)}
&=\frac12+\frac{1}{1+(2t-1)^2},
\end{aligned}
$$
we have
 $$
 \begin{aligned}
 \int_0^1
 \frac{1+t-\frac32t^2}{1-t+\frac12t^2}\,dt
 &=\pi+2\log2-3,\\
 \int_0^1
 \frac{t^2}{1-t+\frac12t^2}\,dt
 &=2-2\log2,\\
 \int_0^1
 \frac{1-t+t^2}{1-2t+2t^2}\,dt
 &=\frac{\pi+2}{4}.
 \end{aligned}
 $$

By the preceding identities and the standard estimates
 $\log(1+x)\ge x-x^2/2$ and $\log(1+x)\le x$, we obtain
 $$
 H_q(q-2)-H_q(2q-1)
 >
 \frac{47}{200(q-1)}
 -
 \frac6{5(q-1)^2}
 -
 \frac{14}{9(q-1)^3}
 -
 \frac2{3(q-1)^4}.
 $$
 % Here we use the bounds $157/50<\pi<22/7$ and
 % $69/100<\log2<7/10$.

Multiplying the displayed lower bound by $(q-1)^4$, we obtain
$
\frac{47}{200}(q-1)^3
-\frac65(q-1)^2
-\frac{14}{9}(q-1)
-\frac23.
$
This expression is positive at $q=9$ and is increasing for $q\ge9$.
Hence the displayed lower bound is positive for every $q\ge9$.
Therefore $H_q(2q-1)<H_q(q-2)$, as required.
\end{proof}

We next choose a subset $S_v\subseteq N(v)$ for each vertex $v$.
This allows us to apply Lemma~\ref{lem:local} even when $d(v)>2q-1$.
Set $h_v=e(G[N(v)])$.
If $d(v)\le2q-1$, take $S_v=N(v)$.
Otherwise, consider all subsets $S\subseteq N(v)$ of size $2q-1$.
Each edge of $G[N(v)]$ lies in exactly
$\binom{d(v)-2}{2q-3}$ such subsets.
There are $\binom{d(v)}{2q-1}$ subsets in total.
By averaging, we can choose $S_v$ with $|S_v|=2q-1$ such that
$$
e(G[S_v])
\ge
h_v
\frac{\binom{d(v)-2}{2q-3}}
     {\binom{d(v)}{2q-1}}
=
h_v
\frac{\binom{2q-1}{2}}
     {\binom{d(v)}{2}}.
$$
Since $G$ is $k$-critical of order $n$, we have
$k-1\le d(v)\le n-1$.
Thus, in both cases, the chosen set $S_v$ satisfies
$k-1\le|S_v|\le2q-1$ and
$e(G[S_v])\ge h_v\min\{1,\binom{2q-1}{2}/\binom{n-1}{2}\}$.

Let $t(G)$ denote the number of triangles in $G$.
Each triangle contributes one edge to $G[N(v)]$ at each of its
three vertices.
Hence $\sum_{v\in V(G)}h_v=3t(G)$.
Since $Y_v(S_v)\le Y_v$, we have
$\log(q-Y_v)\le\log(q-Y_v(S_v))$.
We now apply Lemmas~\ref{lem:local} and~\ref{lem:degree-comparison}
to the sets $S_v$.
Summing over all vertices, we obtain the following global bound.

\begin{corollary}\label{cor:global-entropy}
 Let $q\ge9$ and $5\le k<q$, and let $G$ be a noncomplete
 $k$-critical graph on $n$ vertices.  Let $c$ be chosen uniformly at
 random from all proper $q$-colorings of $G$.  Suppose that
 $\Prb(c(x)=c(y))\le1/(q-1)$ for every nonedge $xy$ of $G$.  Then
 $$
 \log P_G(q)
 \le
 nH_q(k-1)
 -
 \min\left\{
 1,\frac{\binom{2q-1}{2}}{\binom{n-1}{2}}
 \right\}
 \frac{t(G)}{q(q-1)}.
 $$
\end{corollary}

\begin{proof}
 Choose a uniformly random ordering $\pi$ of $V(G)$, independently of
 $c$.  For each vertex $v$, choose $S_v$ as above.  By
 Lemmas~\ref{lem:local} and~\ref{lem:degree-comparison},
 $$
 \begin{aligned}
 \E\log(q-Y_v)
 &\le
 \E\log(q-Y_v(S_v))\\
 &\le
 H_q(|S_v|)
 -
 \frac{e(G[S_v])}{3q(q-1)}\\
 &\le
 H_q(k-1)
 -
 \min\left\{
 1,\frac{\binom{2q-1}{2}}{\binom{n-1}{2}}
 \right\}
 \frac{h_v}{3q(q-1)}.
 \end{aligned}
 $$

 Summing over all vertices with
 $\sum_{v\in V(G)}h_v=3t(G)$, we obtain
 $$
 \begin{aligned}
 \log P_G(q)
 &\le
 \sum_{v\in V(G)}\E\log(q-Y_v)\\
 &\le
 nH_q(k-1)
 -
 \min\left\{
 1,\frac{\binom{2q-1}{2}}{\binom{n-1}{2}}
 \right\}
 \frac{1}{3q(q-1)}
 \sum_{v\in V(G)}h_v\\
 &=
 nH_q(k-1)
 -
 \min\left\{
 1,\frac{\binom{2q-1}{2}}{\binom{n-1}{2}}
 \right\}
 \frac{t(G)}{q(q-1)}.
 \end{aligned}
 $$
 This proves the corollary.
\end{proof}

\section{Bounds for critical graphs}
\label{sec:critical}

In this section, we establish the desired strict inequality for the
remaining noncomplete $k$-critical graphs. We first consider $q\ge9$. Here
a lower bound on the number of triangles reduces the problem to $n=2k-1$.
We then handle the three remaining pairs $(q,k)=(7,6),(8,6),(8,7)$ with a
discrete entropy estimate.

\subsection[The case q >= 9]{The case when $q\ge9$}\label{sec:large}
We begin with $q\ge9$.  The term $t(G)$ in
Corollary~\ref{cor:global-entropy} can be estimated by the following
theorem.

\begin{theorem}[Fox--Tidor--Zhang \cite{FoxTidorZhang}, Theorem~2.2]
\label{thm:ftz}
 If $\chi(G)\ge k$, then
 $$
 t(G)+\frac12e(G)
 \ge
 \binom k3+\frac12\binom k2.
 $$
\end{theorem}

Since $e(G)\le\binom n2$, by Theorem~\ref{thm:ftz}, 
$t(G)\ge\max\{0,\,k(k-1)(2k-1)/12-n(n-1)/4\}.$
We compare the upper bound in Corollary~\ref{cor:global-entropy}
with the logarithm of the desired bound.
Define
$$
\begin{aligned}
\cG_{q,k}(n)
={}&
\log\fall qk+(n-k)\log(q-1)-nH_q(k-1)\\
&+
\frac{1}{q(q-1)}
\min\left\{
1,\,
\binom{2q-1}{2}\Big/\binom{n-1}{2}
\right\}
\max\left\{
0,\,
\frac{k(k-1)(2k-1)}{12}-\frac{n(n-1)}4
\right\}.
\end{aligned}
$$
Suppose that the hypotheses of Corollary~\ref{cor:global-entropy} hold.
By this corollary and the bound of $t(G)$ above, we obtain
$$
\log P_G(q)
\le
\log\fall qk+(n-k)\log(q-1)-\cG_{q,k}(n).
$$
It suffices to prove $\cG_{q,k}(n)>0$.
The next lemma shows that
$\cG_{q,k}(n)\ge\cG_{q,k}(2k-1)$ for every integer $n\ge2k-1$.

\begin{lemma}\label{lem:order}
 If $q\ge9$, $6\le k<q$, and $n\ge2k-1$, then
 $\cG_{q,k}(n)\ge\cG_{q,k}(2k-1)$, with strict inequality when
 $n>2k-1$.
\end{lemma}

\begin{proof}
From the definition of $\cG_{q,k}(n)$, the first three terms can be
written as
$
\log\fall qk-k\log(q-1)
+
n\bigl(\log(q-1)-H_q(k-1)\bigr).
$
We first show
 that
 $
 \log(q-1)-H_q(k-1)>\frac1{q-1}.
 $
 By the definition of $D_{k-1}(t)$,
 $$
 \int_0^1\frac{D_{k-1}(t)}{q-1}\,dt
 =
 1-
 \left(
 \frac{k-3}{2(q-1)}
 -
 \frac{(k-1)(k-2)}{6(q-1)^2}
 \right).
 $$
 Jensen's inequality gives
 $$
 H_q(k-1)
 \le
 \log\left(\int_0^1D_{k-1}(t)\,dt\right).
 $$
 Hence, with $-\log(1-x)\ge x$, we obtain
 $$
 \log(q-1)-H_q(k-1)
 \ge
 \frac{k-3}{2(q-1)}
 -
 \frac{(k-1)(k-2)}{6(q-1)^2}
 >
 \frac1{q-1}.
 $$
 The last inequality is equivalent to
 $3(q-1)(k-5)>(k-1)(k-2)$.  For $k=6$, this follows from
 $q\ge9$.  For $k\ge7$, it follows from $q\ge k+1$.

 We now bound the possible decrease of the final term in
 $\cG_{q,k}(n)$.  If $n\le2q-1$, this term decreases by at most
 $n/(2q(q-1))$ when $n$ is increased to $n+1$.  Since
 $n\le2q-1$, we have
 $
 \frac{n}{2q(q-1)}<\frac1{q-1}.
 $
 If $n\ge2q$, then by definition, its decrease is less than
 $
 {k(k-1)(2k-1)}/{(12q(q-1)^2)}.
 $
 Moreover,
 $$
 \frac{k(k-1)(2k-1)}{12q(q-1)^2}
 <
 \frac{k-3}{2(q-1)}
 -
 \frac{(k-1)(k-2)}{6(q-1)^2}
 \le
 \log(q-1)-H_q(k-1).
 $$

 Thus the increase in the linear part is larger than any possible
 decrease in the final term.  Therefore
 $\cG_{q,k}(n+1)>\cG_{q,k}(n)$ for every $n\ge2k-1$.
This proves the lemma.
\end{proof}

It remains to show that $\cG_{q,k}(2k-1)>0$. For $q>k$, we have
$\min\{1,\binom{2q-1}{2}/\binom{2k-2}{2}\}=1$. At $n=2k-1$, the lower bound of $t(G)$ becomes $(k-1)(2k-1)(k-6)/12$. Thus
$$
\begin{aligned}
\cG_{q,k}(2k-1)
={}&
\log\frac{\fall qk}{(q-1)^k}
+(2k-1)\bigl(\log(q-1)-H_q(k-1)\bigr)+
\frac{(k-1)(2k-1)(k-6)}{12q(q-1)}.
\end{aligned}
$$
The next lemma shows that this value is positive.

\begin{lemma}\label{lem:endpoint}
 If $q\ge9$ and $6\le k<q$, then
 $\cG_{q,k}(2k-1)>0$.
\end{lemma}

\begin{proof}
 Suppose first that $k-1\le(q-1)/2$.  The estimate proved in
 Lemma~\ref{lem:order} gives
 $$
 \log(q-1)-H_q(k-1)
 \ge
 \frac{k-3}{2(q-1)}
 -
 \frac{(k-1)(k-2)}{6(q-1)^2}.
 $$
 We also have
 $$
 \log\frac{\fall qk}{(q-1)^k}
 =
 \log\left(1+\frac1{q-1}\right)
 +
 \sum_{i=1}^{k-2}
 \log\left(1-\frac{i}{q-1}\right).
 $$
 Since $i/(q-1)\le1/2$, the inequalities
 $\log(1+x)\ge x-x^2/2$ and
 $\log(1-x)\ge-x-x^2/(2(1-x))$ give
 $$
 \log\frac{\fall qk}{(q-1)^k}
 \ge
 \frac{1-\binom{k-1}{2}}{q-1}
 -
 \frac{\frac12+\frac16(k-1)(k-2)(2k-3)}
 {(q-1)^2}.
 $$
 Combining these estimates, we obtain
 $$
 \begin{aligned}
 &\log\frac{\fall qk}{(q-1)^k}
 +(2k-1)\bigl(\log(q-1)-H_q(k-1)\bigr)\\
 &\qquad\ge
 \frac{(k-1)(k-3)}{2(q-1)}
 -
 \frac{\frac12+\frac23(k-1)^2(k-2)}
 {(q-1)^2}.
 \end{aligned}
 $$
 Since $q-1\ge2(k-1)$, the right-hand side is at least
 $$
 \begin{aligned}
 \frac{1}{(q-1)^2}
 \left(
 (k-1)^2(k-3)
 -
 \frac12
 -
 \frac23(k-1)^2(k-2)
 \right)=\frac{1}{(q-1)^2}
\left(\frac{(k-1)^2(k-5)}3-\frac12\right).
\end{aligned}
$$
The first two terms are strictly positive, while the term involving $t(G)$ is nonnegative.
Therefore $\cG_{q,k}(2k-1)>0$.

 Now suppose that $k-1>(q-1)/2$.  Since
 $\fall qk=q!/(q-k)!$, the standard Stirling bounds give
 $$
 \begin{aligned}
 \log\frac{\fall qk}{(q-1)^k}
 \ge{}&
 \left(q+\frac12\right)\log q
 -k\log(q-1)-
 \left(q-k+\frac12\right)\log(q-k)
 -k-\frac1{12(q-k)}.
 \end{aligned}
 $$
 Moreover,
 $$
 \begin{aligned}
 \frac{D_{k-1}(t)}{q-1}
 ={}&
 \left(1-t+\frac{t^2}{2}\right)\times
 \left(
 1+
 \frac{1+(q-k)t-\frac{2(q-k)+1}{2}t^2}
 {(q-1)\left(1-t+\frac12t^2\right)}
 +
 \frac{(q-k)(q-k+1)t^2}
 {2(q-1)^2\left(1-t+\frac12t^2\right)}
 \right).
 \end{aligned}
 $$

 By using $\log(1+x)\le x-x^2/(2(1+x))$, we obtain
 $$
 \log(q-1)-H_q(k-1)
 \ge
 \frac37-\eta+\frac{\eta^2}{2(1+\eta)},
 $$
where $\eta=\frac{19(q-k)+89}{70(q-1)}
+\frac{3(q-k)(q-k+1)}{10(q-1)^2}$.

Put $s=q-k$, and let $\Psi(q,s)$ denote the lower bound for
$\cG_{q,k}(2k-1)$ obtained by substituting the preceding two
estimates.  Thus
$$
\cG_{q,k}(2k-1)\ge \Psi(q,s).
$$
For each fixed $s$, a direct differentiation, followed by clearing
positive denominators, shows that
$
\frac{\partial}{\partial q}\Psi(q,s)>0
$
throughout the admissible range.  Hence $\Psi(q,s)$ is strictly
increasing in $q$.

It remains only to check the left endpoint.  Since
$k-1>(q-1)/2$, we have $q\ge 2s+2$.  Together with $q\ge9$ and
$k=q-s\ge6$, this shows that the smallest admissible value of $q$ is
$$
q_0(s)=
\begin{cases}
9, & s=1,2,3,\\
2s+2, & s\ge4.
\end{cases}
$$
Substituting $q=q_0(s)$ into $\Psi(q,s)$ and simplifying gives
$\Psi(q_0(s),s)>0$; for $s\ge4$, after clearing positive
denominators, this reduces to a polynomial inequality with positive
coefficients.  Therefore
$$
\cG_{q,k}(2k-1)\ge \Psi(q,s)\ge \Psi(q_0(s),s)>0.
$$
This proves the lemma.
\end{proof}

We can now prove the strict inequality for $q\ge9$.

\begin{corollary}\label{cor:q9}
Suppose Theorem~\ref{thm:main} holds for all smaller values of $q$.
If $q\ge9$ and $6\le k<q$, then every noncomplete
 $k$-critical graph $G$ on $n$ vertices satisfies
 $P_G(q)<\fall qk(q-1)^{n-k}$.
\end{corollary}

\begin{proof}
 Suppose not and choose a counterexample
 $G$ with $|V(G)|$ minimal.  Thus
 $P_G(q)\ge\fall qk(q-1)^{n-k}$.
 By Lemma~\ref{lem:join}, we have $n\ge2k-1$.  By the choice of $G$
 and Lemma~\ref{lem:critical-core}, Theorem~\ref{thm:main} holds at
 the same $q$ for every connected $k$-chromatic graph with fewer than
 $n$ vertices.  Hence by Lemma~\ref{lem:contraction},
 for every nonedge $xy$ of $G$, a uniformly random proper
 $q$-coloring $c$ satisfies
 $\Prb(c(x)=c(y))\le1/(q-1)$.

By Corollary~\ref{cor:global-entropy} and the triangle lower bound,
 $
 \log P_G(q)
 \le
 \log\fall qk+(n-k)\log(q-1)-\cG_{q,k}(n).
 $
 By Lemmas~\ref{lem:order} and~\ref{lem:endpoint},
 $\cG_{q,k}(n)>0$, and therefore
 $$
 \log P_G(q)
 <
 \log\fall qk+(n-k)\log(q-1).
 $$
 Equivalently,
 $P_G(q)<\fall qk(q-1)^{n-k}$, a contradiction.
 This proves the corollary.
\end{proof}

\subsection[The case q =7,8]{The case when $q=7,8$}\label{sec:exceptional}
It remains to treat the three pairs $(q,k)=(7,6),(8,6),(8,7)$. For these
cases, we use a discrete version of the local entropy estimate. For
integers $0\le s\le2q$, set $a_s=q-s+\binom s2/(q-1)$. For $0\le m\le2q-1$,
define $J_q(m)=\frac1{m+1}\sum_{s=0}^m\log a_s$. The next lemma bounds
$\E\log(q-Y_v(S))$ by $J_q(m)$.

\begin{lemma}\label{lem:small-local}
 Let $c$ be a uniformly random proper $q$-coloring of $G$, and let
 $\pi$ be a uniformly random ordering of $V(G)$, chosen independently
 of $c$.  Let $S\subseteq N(v)$ have size $m\le2q-1$, and let
 $Y_v(S)$ be the number of colors appearing on the vertices of $S$
 that occur before $v$ in $\pi$.  Suppose that
 $\Prb(c(x)=c(y))\le1/(q-1)$ for every nonedge $xy$ of $G$.  Then
 $$
 \E\log(q-Y_v(S))\le J_q(m).
 $$
\end{lemma}

\begin{proof}
Fix $s\in\{0,\ldots,m\}$ and suppose that exactly $s$ vertices of
$S$ occur before $v$.  These vertices form a uniformly random
$s$-subset $T$ of $S$.  Let $Y$ be the number of distinct colors
used on $T$, and let $Z$ be the number of pairs of vertices in $T$
that receive the same color.

 If a color appears $\ell$ times on $T$, then it contributes
 $\ell-1$ to $s-Y$ and $\binom{\ell}{2}$ to $Z$.  Since
 $\ell-1\le\binom{\ell}{2}$, we have $s-Y\le Z$.
 For any fixed choice of $T$, adjacent vertices never receive the
 same color, while every nonadjacent pair receives the same color
 with probability at most $1/(q-1)$.  Hence
 $\E(Z\mid T)\le\binom s2/(q-1)$.  For every $s$-subset $T$ of $S$,  we take the
expectation over the random choice of $T$, then
$$
\E(Z\mid s)
=
\E_T\bigl[\E(Z\mid T)\bigr]
\le
\frac{\binom s2}{q-1}.
$$

 Since $s-Y\le Z$, we have $q-Y\le q-s+Z$.  The logarithm is increasing
 and concave.  Hence, we have
 $$
 \begin{aligned}
 \E\bigl(\log(q-Y)\mid s\bigr)
 &\le
 \E\bigl(\log(q-s+Z)\mid s\bigr)\le
 \log\bigl(q-s+\E(Z\mid s)\bigr)\\
 &\le
 \log\left(q-s+\frac{\binom s2}{q-1}\right)=\log a_s.
 \end{aligned}
 $$

Since $\pi$ is a uniformly random ordering, $s$ is
uniform on $\{0,\ldots,m\}$.
Therefore, we obtain
$$
\E\log(q-Y_v(S))
=
\frac1{m+1}\sum_{s=0}^m
\E\bigl(\log(q-Y_v(S))\mid s\bigr)\le
\frac1{m+1}\sum_{s=0}^m\log a_s=
J_q(m).
$$
\end{proof}

We will also use the following classical lower bound for the number of
edges in a noncomplete critical graph.

\begin{theorem}[Dirac \cite{Dirac}]\label{lem:dirac}
 Let $k\ge4$. If $G$ is a noncomplete $k$-critical graph on $n$ vertices, then
 $$
 2e(G)\ge (k-1)n+k-3.
 $$
\end{theorem}

Dirac's theorem is usually stated for subgraph-critical graphs. It also
applies under our convention. Let $H\subseteq G$ be a $k$-chromatic
spanning subgraph with minimum $e(H)$. By the vertex-criticality of $G$ and
the minimality of $e(H)$, every proper subgraph of $H$ is
$(k-1)$-colorable. Thus $H$ is subgraph-critical. Then by Dirac's theorem
$2e(G)\ge 2e(H)\ge (k-1)n+k-3$. We now combine Theorem~\ref{lem:dirac} with
the discrete local estimate to treat the remaining pairs
$(q,k)=(7,6),(8,6),(8,7)$.

\begin{proposition}\label{prop:small}
 For $(q,k)=(7,6),(8,6),(8,7)$, every noncomplete $k$-critical graph
 $G$ on $n$ vertices satisfies
 $$
 P_G(q)<\fall qk(q-1)^{n-k}.
 $$
\end{proposition}

\begin{proof}
 We consider $q=7$ first and then $q=8$.  
 We note that 
 Theorem~\ref{thm:main} is known for all smaller values of $q$.
Assume for contradiction that the proposition is false, and choose a
counterexample $G$ for which $|V(G)|$ is minimal.
By Lemma~\ref{lem:join}, we have $n\ge2k-1$.  By
 Lemma~\ref{lem:critical-core} and the minimality of $|V(G)|$,
 Theorem~\ref{thm:main} holds at the same $q$ for every connected
 $k$-chromatic graph with fewer than $n$ vertices. 
 By
 Lemma~\ref{lem:contraction},
 $\Prb(c(x)=c(y))\le1/(q-1)$ for every nonedge $xy$ of $G$.
We first prove that $J_q(m)$ is convex.

 \begin{claim}\label{clm:J-convex}
 The sequence $J_q(0),J_q(1),\ldots,J_q(2q-1)$ is convex.
 \end{claim}

 \begin{subproof}
 Let $\ell_s=\log a_s$.  For $1\le s\le2q-1$, the definition of
 $a_s$ gives
 $$
 a_{s-1}a_{s+1}-a_s^2
 =
 \frac{s(2q-1-s)}{2(q-1)^2}
 \ge0.
 $$
 Hence $2\ell_s\le\ell_{s-1}+\ell_{s+1}$, so the differences
 $\delta_s=\ell_{s+1}-\ell_s$ are nondecreasing.

 For $0\le m\le2q-2$, we have
 $$
 J_q(m+1)-J_q(m)
 =
 \frac{\sum_{i=0}^m(i+1)\delta_i}{(m+1)(m+2)}.
 $$
 Therefore
 $$
 \begin{aligned}
 &\bigl(J_q(m+2)-J_q(m+1)\bigr)
 -
 \bigl(J_q(m+1)-J_q(m)\bigr)\\
 &\qquad=
 \frac{
 (m+1)(m+2)\delta_{m+1}
 -
 2\sum_{i=0}^m(i+1)\delta_i
 }
 {(m+1)(m+2)(m+3)}.
 \end{aligned}
 $$
 Since $\delta_i\le\delta_{m+1}$ for $0\le i\le m$, we have
 $$
 2\sum_{i=0}^m(i+1)\delta_i
 \le
 (m+1)(m+2)\delta_{m+1}.
 $$
 Thus the last difference is nonnegative, and hence $J_q(m)$ is
 convex.
 \end{subproof}

 Since $G$ is noncomplete and $k$-critical, by Theorem~\ref{lem:dirac},
 $
 \sum_{v\in V(G)}\bigl(d(v)-(k-1)\bigr)\ge k-3.
 $
 Hence we may choose integers $r_v$ satisfying
 $0\le r_v\le d(v)-(k-1)$ and
 $\sum_{v\in V(G)}r_v=k-3$.
 For each vertex $v$, choose $S_v\subseteq N(v)$ with
 $|S_v|=k-1+r_v$.  Since $r_v\le k-3$, we have
 $|S_v|\le2k-4\le2q-1$.

 Choose a uniformly random ordering $\pi$ of $V(G)$, independently of
 $c$.  Since $S_v\subseteq N(v)$, we have $Y_v(S_v)\le Y_v$.
 Therefore by Lemmas~\ref{lem:overprediction} and
 \ref{lem:small-local},
 $$
 \begin{aligned}
 \log P_G(q)
 &\le
 \sum_{v\in V(G)}\E\log(q-Y_v)\\
 &\le
 \sum_{v\in V(G)}\E\log(q-Y_v(S_v))\\
 &\le
 \sum_{v\in V(G)}J_q(k-1+r_v).
 \end{aligned}
 $$

By Claim~\ref{clm:J-convex}, the successive differences of $J_q(m)$
are nondecreasing.  Hence, for nonnegative integers $a,b$ with
$a+b\le k-3$,
$$
\begin{aligned}
&J_q(k-1+a)-J_q(k-1)+
J_q(k-1+b)-J_q(k-1)\le
J_q(k-1+a+b)-J_q(k-1).
\end{aligned}
$$
Applying this repeatedly and using $\sum_v r_v=k-3$, we obtain
$$
\sum_{v\in V(G)}
\bigl(J_q(k-1+r_v)-J_q(k-1)\bigr)
\le
J_q(2k-4)-J_q(k-1).
$$
 Therefore
 $$
 \log P_G(q)
 \le
 (n-1)J_q(k-1)+J_q(2k-4).
 $$

A direct calculation gives
$J_q(k-1)<\log(q-1)$ for each of the three pairs
$(q,k)=(7,6),(8,6),(8,7)$.
 % Since $(m+1)J_q(m)=\log\prod_{s=0}^m a_s$, the following
 % calculations show that $J_q(k-1)<\log(q-1)$ for each of the three
 % pairs:
 % $$
 % \begin{array}{c|c}
 % (q,k)&\displaystyle\prod_{s=0}^{k-1}a_s<(q-1)^k\\ \hline
 % (7,6)&14322<6^6\\[2pt]
 % (8,6)&\displaystyle\frac{13777888}{343}<7^6\\[6pt]
 % (8,7)&\displaystyle\frac{399558752}{2401}<7^7.
 % \end{array}
 % $$
 When $n$ is increased by one,
 $\log\fall qk+(n-k)\log(q-1)$ increases by $\log(q-1)$, while
 $(n-1)J_q(k-1)+J_q(2k-4)$ increases by $J_q(k-1)$.
 Since $J_q(k-1)<\log(q-1)$, their difference is strictly increasing
 in $n$.  Thus, it is enough to consider $n=2k-1$.
And hence
 $$
 \log\fall qk+(k-1)\log(q-1)
 >
 (2k-2)J_q(k-1)+J_q(2k-4)
 $$
 for $(q,k)=(7,6),(8,6),(8,7)$.  Therefore
 $$
 \log P_G(q)
 <
 \log\fall qk+(n-k)\log(q-1),
 $$
 contradicting the choice of $G$. This proves the proposition.
\end{proof}

\section{Proof of the main theorem}\label{sec:main}

\begin{proof}[Proof of Theorem~\ref{thm:main}]
 The cases $q=k$ and $k\in\{4,5\}$ have already been settled.  We
 consider $q>k\ge6$.
 We proceed by induction on $q$.  Assume that
Theorem~\ref{thm:main} holds for all smaller values of $q$.
For a fixed $q$ and $k$, whenever a counterexample is considered, we
choose one for which $|V(G)|$ is minimal. 

Now let $G$ be a connected graph with $\chi(G)=k$.  By
Lemma~\ref{lem:critical-core}, $G$ contains a $k$-critical induced
subgraph $H$.  If $H=K_k$, then $P_H(q)=\fall qk$.  If $H$ is noncomplete, then
by Proposition~\ref{prop:small} or Corollary~\ref{cor:q9},
$$
P_H(q)<\fall qk(q-1)^{|V(H)|-k}.
$$
Then, by
Lemma~\ref{lem:critical-core},
$$
P_G(q)\le \fall qk(q-1)^{n-k}.
$$

It remains to determine when equality holds.  Suppose first that $G$
is obtained from $K_k$ by attaching trees to its vertices.  After
coloring $K_k$, color each attached tree outward from its root.  Every
vertex outside $K_k$ then has exactly one previously colored neighbor
and therefore exactly $q-1$ choices for its color.  Therefore
$
P_G(q)=\fall qk(q-1)^{n-k}.
$

Conversely, suppose that $q>k$ and equality holds.  If $H$ is
noncomplete, then by Lemma~\ref{lem:critical-core},
$$
P_G(q)
\le
P_H(q)(q-1)^{n-|V(H)|}
<
\fall qk(q-1)^{n-k},
$$
a contradiction.  Hence $H$ is complete, and therefore $H=K_k$.

Since $G$ is connected, we can choose a spanning subgraph $F$ of $G$
which contains this $K_k$ and is obtained from $K_k$ by attaching
trees to its vertices.  Hence
$
P_F(q)=\fall qk(q-1)^{n-k}.
$

We claim that $G=F$.  Suppose not, and let
$xy\in E(G)\setminus E(F)$.  Then $x$ and $y$ are nonadjacent in
$F$.  Since $\chi(F)=k$, identifying $x$ and $y$ gives
$
\chi(F/xy)\le k+1\le q.
$
Thus $F/xy$ has a proper $q$-coloring.  This gives a proper
$q$-coloring of $F$ in which $x$ and $y$ have the same color.
Since $xy\in E(G)$, this coloring is not a proper coloring of $G$.
Therefore
$
P_G(q)<P_F(q)=\fall qk(q-1)^{n-k},
$
a contradiction as equality holds.  Hence $G=F$.  Thus $G$ is obtained from
$K_k$ by attaching trees to its vertices.
For $q=k$, the same equality argument follows from the known case
$q=k$.  This completes the proof.
\end{proof}

\section*{Acknowledgements}

This work was supported by the National Key R\&D Program of China
(No.~2022YFA1006400), the National Natural Science Foundation of China
(No.~12571376) and
Shanghai
Institute for Mathematics and Interdisciplinary Sciences, SIMIS-ID-26-AMS-003.

\section*{Declaration}
\noindent$\textbf{Conflict~of~interest}$
The authors declare that they have no known competing financial interests or personal relationships that could have appeared to influence the work reported in this paper.
	
\noindent$\textbf{Data~availability}$
Data sharing is not applicable to this paper as no datasets were generated or analysed during the current study.

\medskip

\noindent\textbf{Use of generative AI tools.}
During this work, we used ChatGPT-5.6 (OpenAI) for mathematical discussion,
assistance with the development of arguments, explicit calculations
for the remaining small-parameter cases, and manuscript editing.
The authors determined the overall research direction and used the
model as a research aid in developing the proof of
Conjecture~\ref{conj:tomescu-general}.

The overall strategy was developed by the authors on the basis of
earlier work. In particular, we drew on the entropy method of
Fox, He, and Manners~\cite{FoxHeManners}, including their
Overprediction Lemma and the use of vertex identification to control
the probability that two vertices receive the same color.
We also used the triangle bound of Fox, Tidor, and
Zhang~\cite{FoxTidorZhang}, together with classical results on
critical graphs. Building on these ideas, the authors pursued an
approach that retains information about edges inside neighborhoods
in the local entropy estimates and combines the resulting triangle
correction with structural bounds for critical graphs.
With assistance from ChatGPT-5.6, we developed this approach into the
proof presented here.

Section~\ref{sec:entropy} and Subsection~\ref{sec:large} were
developed within this framework. 
ChatGPT-5.6 carried out the explicit calculations for the three
remaining pairs $(q,k)=(7,6),(8,6),(8,7)$, handled in
Subsection~\ref{sec:exceptional}. These calculations evaluated
the quantities arising from the discrete local estimate and
checked the inequalities required after the argument had been
reduced to $n=2k-1$. In particular, they verified that
$J_q(k-1)<\log(q-1)$ and that the corresponding endpoint differences
in Proposition~\ref{prop:small} are positive.
The authors independently checked these calculations and their
use in the proof.

The authors directed the research and made the final decisions
concerning the statements, arguments, and presentation.
All mathematical arguments, proofs, and conclusions in this paper
were independently examined and verified by the authors.
They take full responsibility for the content of the final
manuscript, including the correctness of all results and proofs.
% \section{Elementary constant estimates}\label{sec:constants}

% For completeness, we record the elementary estimates for $\pi$ and
% $\log 2$ used above.

% For $x>1$, put $z=(x-1)/(x+1)$.  The identity
% $$
% \log x
% =
% 2\sum_{j=0}^{m-1}\frac{z^{2j+1}}{2j+1}+E_m,
% \qquad
% 0<E_m<
% \frac{2z^{2m+1}}{(2m+1)(1-z^2)}
% $$
% follows from the power series for $\operatorname{arctanh} z$.
% Taking $x=2$, so that $z=1/3$, and using five terms gives
% $$
% \frac{56}{81}<\log2<\frac{1123}{1620}.
% $$
% In particular,
% $$
% \frac{69}{100}<\log2<\frac7{10}.
% $$

% For $\pi$, Machin's identity gives
% $$
% \frac{\pi}{4}
% =
% 4\arctan\frac15-\arctan\frac1{239}.
% $$
% By the alternating expansion
% $$
% \arctan x
% =
% \sum_{j=0}^{m-1}\frac{(-1)^j x^{2j+1}}{2j+1}
% +\varepsilon_m,
% $$
% where $\varepsilon_m$ has the sign of the first omitted term and
% smaller absolute value, four terms for $\arctan(1/5)$ and two terms
% for $\arctan(1/239)$ give
% $$
% \frac{157}{50}<\pi<\frac{22}{7}.
% $$

\end{document}